\documentclass[11pt,a4paper,reqno]{amsart}

\usepackage{amsfonts}
\usepackage{amsmath}
\usepackage{amssymb}
\usepackage{hyperref}
\usepackage{graphicx}
\usepackage{amsthm}

\usepackage{mathrsfs}
\usepackage{dutchcal}

\usepackage{tikz}

\hypersetup{
  pdftitle={The segment minimizes planar p-capacity at fixed perimeter},
  pdfauthor={Lu Hao},
  pdfsubject={Variational capacity of planar convex sets},
  pdfkeywords={variational capacity, convex sets, perimeter, shape optimization}
}

\newcommand{\capop}{\operatorname{cap}_p}
\newcommand{\caplog}{\operatorname{cap}_{\log}}
\newcommand{\eps}{\varepsilon}

\numberwithin{equation}{section}
\newtheorem{theorem}{Theorem}[section]
\newtheorem{lemma}[theorem]{Lemma}

\newtheorem{corollary}[theorem]{Corollary}
\newtheorem{proposition}[theorem]{Proposition}

\allowdisplaybreaks

\begin{document}

\author{Lu Hao}
\address{Universit\"{a}t Bielefeld, Fakult\"{a}t f\"{u}r Mathematik, Postfach 100131, D-33501, Bielefeld, Germany}
\email{luhao98math@gmail.com}

\title[Planar $p$-capacity at fixed perimeter]{The segment minimizes planar $p$-capacity at~fixed~perimeter}


\begin{abstract}
For $1<p<2$ and $P>0$, we prove that the only minimizers of variational
$p$-capacity among compact convex sets in the plane with perimeter $P$
are line segments of length $P/2$. This answers a question of Bucur,
Fragalà and Lamboley, who reduced the problem to triangles. 
\end{abstract}
\maketitle
\tableofcontents

\section{Introduction}\label{sec:intro}

Let $1<p<2$ and $P>0$. We consider the problem of minimizing the
variational $p$-capacity among compact convex sets in $\mathbb R^2$
with prescribed perimeter $P$. We denote the $p$-capacity and perimeter
of a compact convex set $K$ by $\capop(K)$ and $P(K)$, respectively,
and write $I_s$ for a segment of length $s$. In particular, we take
$P(I_s)=2s$, in accordance with the continuity of perimeter under
Hausdorff convergence. The precise definitions are given in
Section~\ref{sec:setting}.

The problem is related to a classical conjecture of Pólya and Szegő
on the minimization of Newtonian capacity among convex sets in
$\mathbb R^3$ with prescribed surface area. The conjecture asserts
that a planar disk attains the minimum~\cite{bfl,bucur-aim}.
The corresponding problem for logarithmic capacity in the plane
was solved by Pólya and Schiffer and later by Pommerenke.
More precisely, every compact convex set $K\subset\mathbb R^2$
of positive perimeter satisfies
\[
\caplog(K)\ge\frac{P(K)}{8},
\]
with equality if and only if $K$ is a segment. See~\cite[p.~51, Problem~11]{pommerenke}
and~\cite[p.~278]{solynin}.

In 2003, Colesanti and Salani~\cite{colesanti} proved the Brunn--Minkowski
inequality for the $p$-capacity of convex bodies in $\mathbb R^n$ for $1<p<n$.
In the plane, this inequality and the additivity of perimeter under
Minkowski addition restrict the possible minimizers.
In 2012, Bucur, Fragalà and Lamboley~\cite[Theorem~2.1 and Remark~2.4]{bfl}
reduced the problem to possibly degenerate triangles. They left open whether
a segment minimizes $p$-capacity for every $1<p<2$.

In 2017, Xiao~\cite[Theorem~2.1]{xiao-area} obtained a lower bound
for $p$-capacity in terms of surface area, which in dimension two
gives a lower bound in terms of perimeter. This inequality, however,
does not identify the sharp lower bound for planar convex sets.

The minimization problem was studied again by Bucur, Fan, Ftouhi,
Laugesen and Oudet at the 2024 AIM workshop on symmetry breaking
of optimal shapes~\cite{bucur-aim}. Their discussion focused on
excluding nondegenerate triangles as minimizers. Among the approaches
considered were Serrin-type results for triangles and numerical
methods for comparing their $p$-capacities.

We prove that segments are the only minimizers for every $1<p<2$.

\begin{theorem}\label{thm:main}
	Let $1<p<2$. Every compact convex set $K\subset\mathbb R^2$
	of perimeter $P>0$ satisfies
	\begin{equation}\label{eq:main}
		\capop(K)\ge
		\left(\frac{P}{2}\right)^{2-p}\capop(I_1).
	\end{equation}
	Equality holds if and only if $K$ is a segment of length $P/2$.
\end{theorem}

By homogeneity, the right-hand side of~\eqref{eq:main} is $\capop(I_{P/2})$.
If the admissible sets are required to have nonempty interior,
the infimum is still $\capop(I_{P/2})$, but it is not attained.
This follows from Theorem~\ref{thm:main} and Lemma~\ref{lem:capacity-continuity}
by considering rectangles of side lengths $P/2-\eta$ and $\eta$
as $\eta\downarrow0$.

The main step is to exclude nondegenerate triangles as minimizers.
Let $T'$ be the image of such a triangle $T$ under a half-turn about the
midpoint of a longest side. Then $T\cup T'$ is a parallelogram and
$T\cap T'$ is that side. By submodularity of $p$-capacity and the
Brunn--Minkowski inequality, we reduce the problem to a lower bound for
the $p$-capacity of a rhombus of side length one (Lemma~\ref{lem:triangle}).

When the angle is small, we estimate the $p$-energy of the capacitary
potential of the longer diagonal inside the rhombus. For the remaining
angles, we use an exterior conformal map or planar inverse curvature
flow, depending on $p$. Section~\ref{sec:assembly} specifies where
each estimate applies.

The inverse curvature flow argument also yields a lower bound
for the $p$-capacity of convex polygons in terms of their
side lengths and outward unit normals
(see Proposition~\ref{prop:flow}).

\section{Preliminaries}\label{sec:setting}

Fix $1<p<2$. Let $\mathcal K$ be the class of nonempty compact convex sets
in $\mathbb R^2$. For a compact set $K\subset\mathbb R^2$, its variational
$p$-capacity is defined by
\begin{equation}\label{eq:capacity}
  \capop(K)=\inf\left\{\int_{\mathbb R^2}|\nabla v|^p\,dx
        \;\middle|\;v\in C^\infty_c(\mathbb R^2),\ v\ge1\text{ on }K\right\}.
\end{equation}
The $p$-capacity is invariant under rigid motions, is monotone under
inclusion, and satisfies $\capop(\lambda K)=\lambda^{2-p}\capop(K)$ for
$\lambda>0$. We take $I_s=[-s/2,s/2]\times\{0\}$ for $s>0$. Throughout
the paper, we use the notation
\begin{equation}\label{eq:notation}
 \eps=p-1,\qquad d=2-p,\qquad q=\frac{d}{\eps},\qquad
 C_S=\capop(I_1),\qquad J(K)=\left(\frac{\capop(K)}{C_S}\right)^{1/d}.
\end{equation}
Since $\dim_{\mathrm H} I_1=1>2-p$, we have $C_S>0$~\cite[\S2]{akman}.
Thus $J$ is well defined, and $J(I_s)=s$ by homogeneity. We also have
$\eps=1/(1+q)$ and $d=q/(1+q)$.

\subsection{Capacitary potentials}\label{subsec:potentials}

For $K\in\mathcal K$ of positive $p$-capacity, let $u_K$ be its capacitary
potential. It is the continuous function equal to one on $K$, $p$-harmonic
in $\mathbb R^2\setminus K$, and tending to zero at infinity. It satisfies
$0\le u_K\le1$ and $\int_{\mathbb R^2}|\nabla u_K|^p\,dx=\capop(K)$
\cite[Eq.~(2.3) and Lemma~4.1]{akman}.

The infimum in~\eqref{eq:capacity} is unchanged if taken over continuous
functions $v\in W^{1,p}_{\rm loc}(\mathbb R^2)$ such that
$\nabla v\in L^p(\mathbb R^2)$, $v\ge1$ on $K$, and $v(x)\to0$ as
$|x|\to\infty$. It is also unchanged if taken over functions in
$C_c^\infty(\mathbb R^2)$ with values in $[0,1]$ that equal one on a
neighborhood of $K$.
Indeed, for any $v$ in the former class and $0<\delta<1/2$, the function
\[
 v_\delta=\min\{1,\max\{0,(v-\delta)/(1-2\delta)\}\}
\]
has compact support, equals one on the open set $\{v>1-\delta\}$
containing $K$, and satisfies
$\int_{\mathbb R^2}|\nabla v_\delta|^p\,dx\le
(1-2\delta)^{-p}\int_{\mathbb R^2}|\nabla v|^p\,dx$.
Convolving $v_\delta$ with a nonnegative smooth mollifier of sufficiently
small support gives a function in the latter class without increasing
its $p$-energy. Letting $\delta\downarrow0$ proves the two assertions.
In particular, $u_K$ attains the infimum over the continuous functions
specified above.

For the upper bounds below, it suffices to assume local Sobolev regularity
and finite $p$-energy on $\mathbb R^2\setminus K$, retaining continuity on
$\mathbb R^2$ and the conditions on $K$ and at infinity.
Indeed, $v_\delta=1$ near $K$, so the same argument gives
$\capop(K)\le\int_{\mathbb R^2\setminus K}|\nabla v|^p\,dx$.

\subsection{Continuity of perimeter and capacity}\label{subsec:continuity}

For $K\in\mathcal K$ and $r\ge0$, put
$K_r=\{x\in\mathbb R^2:\operatorname{dist}(x,K)\le r\}$. The Hausdorff
distance $d_H(K,L)$ is the infimum of all $r\ge0$ such that $K\subset L_r$
and $L\subset K_r$. For $K\in\mathcal K$ with nonempty interior, let $P(K)$ be the length
of $\partial K$. We extend $P$ to all of $\mathcal K$ by continuity
with respect to $d_H$. In particular, $P(I_s)=2s$ and
$P(\{x\})=0$~\cite[p.~87 and Remark~3.16]{hug-weil}. Perimeter is
invariant under rigid motions. For $P>0$, set
$\mathcal K_P=\{K\in\mathcal K:P(K)=P\}$.

\begin{lemma}[Hausdorff continuity of $p$-capacity]\label{lem:capacity-continuity}
Let $K_j,K\in\mathcal K$. If $d_H(K_j,K)\to0$, then
$\capop(K_j)\to\capop(K)$. The limit $K$ may be a segment or a point.
\end{lemma}

\begin{proof}
Hausdorff convergence implies that $K$ and the sets $K_j$ lie in a
common ball. The assertion follows from Akman, Gong, Hineman, Lewis and
Vogel~\cite[Lemma~13.1]{akman} with $n=2$ and
$\mathcal A(\xi)=|\xi|^{p-2}\xi$.
\end{proof}

We shall also use the Blaschke selection theorem. Every sequence in
$\mathcal K$ contained in a common ball has a subsequence converging in
$d_H$ to a member of $\mathcal K$~\cite[Theorem~3.4]{hug-weil}.

\subsection{Minkowski addition}\label{subsec:minkowski}

For $K,L\in\mathcal K$, their Minkowski sum is
$K+L=\{x+y:x\in K,\ y\in L\}$. Perimeter is additive under Minkowski
addition in the plane, so $P(K+L)=P(K)+P(L)$~\cite[Theorem~3.9(a),(c)]{hug-weil}.
If $K$ and $L$ have positive $p$-capacity, the Brunn--Minkowski inequality
for $p$-capacity gives
\begin{equation}\label{eq:bm}
 J(K+L)\ge J(K)+J(L).
\end{equation}
Equality holds precisely when $L=x_0+\lambda K$ for some
$x_0\in\mathbb R^2$ and $\lambda>0$. Such sets are called homothetic.
Colesanti and Salani proved the inequality for compact convex sets with
nonempty interior~\cite{colesanti}. The version that includes segments follows from
\cite[Theorem~A]{akman} with $\mathcal A(\xi)=|\xi|^{p-2}\xi$.

A set $K\in\mathcal K$ with positive perimeter is called indecomposable
under Minkowski addition if, whenever $K=K_1+K_2$ with $K_1,K_2\in\mathcal K$
of positive diameter, $K_1$ and $K_2$ are homothetic. In the plane, the
only such sets are segments and nondegenerate triangles~\cite[proof of Theorem~2.1]{bfl}.

\section{Reduction to an estimate for rhombi}\label{sec:triangles}

\subsection{The reduction to triangles}

Fix $P>0$ and take a minimizing sequence for $J(K)/P(K)$ in $\mathcal K_P$.
Translate each set so that it contains the origin. Since
$\operatorname{diam}K\le P(K)/2$, all sets lie in a fixed ball.
By the Blaschke selection theorem, a subsequence converges in Hausdorff
distance to some $K\in\mathcal K$. Continuity of perimeter gives $P(K)=P$,
and Lemma~\ref{lem:capacity-continuity} gives convergence of the capacities.
Thus $K$ attains the minimum, say $m$. The ratio is invariant under dilations, so $m$
is the minimum for every positive perimeter.

Now let $K$ be any minimizer. Suppose $K=K_1+K_2$ for nonhomothetic
$K_1,K_2\in\mathcal K$ of positive diameter. Each contains a segment of positive capacity. The strict
inequality in~\eqref{eq:bm} and additivity of perimeter under Minkowski
addition give
\[
 J(K)>J(K_1)+J(K_2)\ge m\{P(K_1)+P(K_2)\}=mP(K).
\]
This contradicts $J(K)=mP(K)$. Thus a minimizer is indecomposable under
Minkowski addition and hence is a segment or a triangle by
Section~\ref{subsec:minkowski}. Since every segment
has $J/P=1/2$, it suffices to prove $J(T)>P(T)/2$ for every nondegenerate
triangle $T$.

\subsection{Comparison with a rhombus}

Let $a\le b\le c$ be the side lengths of $T$, let $\gamma$ be the angle
opposite $c$, and put $\alpha=\min\{\gamma,\pi-\gamma\}$. For
$0<\alpha\le\pi/2$, let $D_\alpha$ be a rhombus of side length one
with an interior angle $\alpha$. Set
\[
 b_p(\alpha)=\tfrac12 J(D_\alpha).
\]
Since $D_\alpha$ is the Minkowski sum of two nonparallel unit segments when
$\alpha>0$, the strict inequality in~\eqref{eq:bm} gives $b_p(\alpha)>1$.

\begin{lemma}\label{lem:triangle}
For a nondegenerate triangle $T$, the inequality $J(T)>P(T)/2$ follows if
\begin{equation}\label{eq:criterion}
 b_p(\alpha)-1>m_T,\qquad m_T=\frac{\eps(a+b-c)^2}{8ac}.
\end{equation}
\end{lemma}

\begin{figure}[htbp]
\centering
\begin{tikzpicture}[x=0.97cm,y=0.97cm,font=\small,line cap=round,line join=round]
  \coordinate (A) at (-2,0);
  \coordinate (B) at (2,0);
  \coordinate (C) at (-.68,1);
  \fill[black!5] (A)--(C)--(B)--cycle;
  \draw (A)--node[above left,inner sep=1.4pt] {$a$}
        (C)--node[above right,inner sep=1.4pt,pos=.64] {$b$} (B)--(A);
  \draw[dashed] (A)--(.68,-1)--(B);
  \fill (0,0) circle (1.0pt);
  \node[below,inner sep=1.4pt] at (0,0) {$M$};
  \node at (-.87,.28) {$T$};
  \node at (.55,-.46) {$T'$};
  \node[above,inner sep=1.2pt] at (1.30,0) {$c$};
  \begin{scope}[shift={(C)}]
   \draw[densely dotted] (0,0)--(37.15:.80);
   \draw[thin] (-142.85:.28) arc[start angle=-142.85,end angle=-20.46,radius=.28];
   \node[font=\scriptsize] at (-81.65:.46) {$\gamma$};
   \draw[thin] (-20.46:.38) arc[start angle=-20.46,end angle=37.15,radius=.38];
   \node[font=\scriptsize] at (9:.56) {$\beta$};
  \end{scope}
  \begin{scope}[shift={(5.10,0)}]
   \pgfmathsetmacro{\halfangle}{(atan(1/1.32)+atan(1/2.68))/2}
   \pgfmathsetmacro{\halfheight}{1.75*tan(\halfangle)}
   \draw (-1.75,0)--(0,\halfheight)--(1.75,0)--(0,-\halfheight)--cycle;
   \draw (-1.75,0)--(1.75,0);
   \draw[dashed] (0,-\halfheight)--(0,\halfheight);
   \draw[thin] (-1.30,0) arc[start angle=0,end angle=\halfangle,radius=.45];
   \node[font=\scriptsize] at (-1.09,.15) {$t$};
   \node[above right,inner sep=1.4pt] at (.85,.51) {$1$};
   \node[right,inner sep=1.8pt,font=\scriptsize] at (0,.34) {$\sin t$};
   \node[below,inner sep=2pt,font=\scriptsize] at (.82,0) {$\cos t$};
  \end{scope}
\end{tikzpicture}
\caption{Left, the triangle $T$ and its half-turn $T'$ about $M$. The dotted
extension marks the exterior angle $\beta=\pi-\gamma$ adjacent to the
interior angle $\gamma$. Right, the half-diagonals of
$D_\alpha$ have lengths $\cos t$ and $\sin t$, where $t=\alpha/2$.}
\label{fig:rotation}
\end{figure}
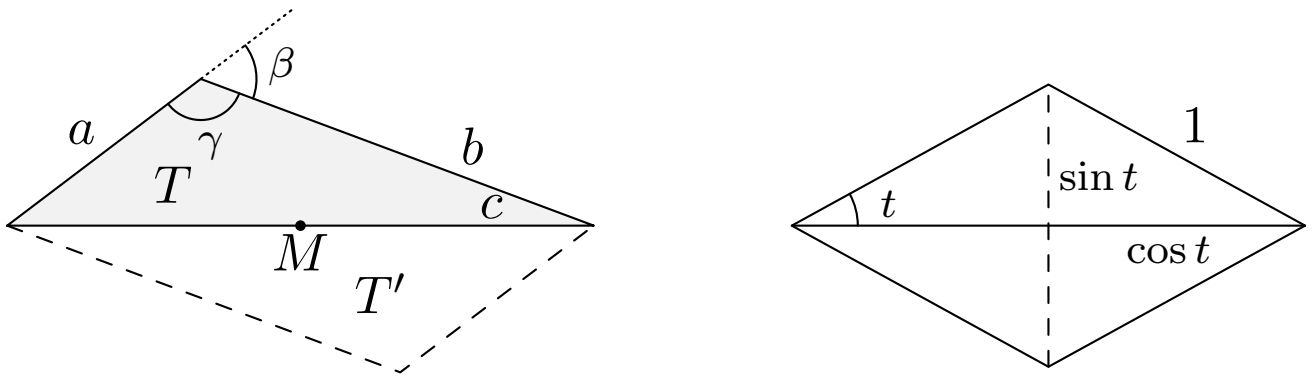

\begin{proof}
Rotate $T$ by $\pi$ about the midpoint $M$ of the side of length $c$, and
call its image $T'$. The union $Q=T\cup T'$ is a parallelogram, and
$T\cap T'$ is the side of length $c$ (Figure~\ref{fig:rotation}).
Set $v=\max\{u_T,u_{T'}\}$ and $w=\min\{u_T,u_{T'}\}$. Then $v$ and $w$
are admissible for $Q$ and $T\cap T'$, respectively. Since
\[
 |\nabla v|^p+|\nabla w|^p
 =|\nabla u_T|^p+|\nabla u_{T'}|^p
 \quad\text{a.e. in }\mathbb R^2,
\]
we obtain
\[
 \capop(Q)+\capop(T\cap T')\le \capop(T)+\capop(T')=2\capop(T).
\]
Dividing by $C_S$ and using $J(T\cap T')=c$ gives
\begin{equation}\label{eq:union}
 2J(T)^d\ge J(Q)^d+c^d.
\end{equation}
Since $0<d<1$ and $a+b>c$, strict concavity gives
$(a+b)^d+c^d<2((a+b+c)/2)^d$. Thus the bound $J(Q)\ge a+b$ alone
does not suffice in~\eqref{eq:union}.

Choose the orientation of $D_\alpha$ so that its sides are parallel to
those of $Q$. Then, up to translation, $Q=aD_\alpha+[0,b-a]e$, where $e$
is a unit vector parallel to a side of length $b$. By~\eqref{eq:bm} if $a<b$,
and by homogeneity if $a=b$,
\[
 J(Q)\ge 2a b_p(\alpha)+b-a=a+b+2a\{b_p(\alpha)-1\}.
\]

Set $L=(a+b+c)/2$ and $s=(a+b-c)/(a+b+c)$. Then $0<s<1$,
$c=L(1-s)$ and $a+b=L(1+s)$. Under condition~\eqref{eq:criterion},
\[
 J(Q)>a+b+\frac{\eps(a+b-c)^2}{4c}
       =L\,\frac{1-s^2d}{1-s}.
\]
The function $\phi(r)=1-(1-r)^d$ is convex on $[0,1]$, with $\phi(0)=0$
and $\phi'(0)=d$. The tangent at zero gives $\phi(s)\ge ds$.
Since $0<ds<1$, convexity gives $\phi(ds^2)\le ds\,\phi(s)\le\phi(s)^2$.
Expanding this
inequality and dividing by $(1-s)^d$ gives
\[
 \left(\frac{1-s^2d}{1-s}\right)^d+(1-s)^d\ge2.
\]
Consequently~\eqref{eq:union} yields $2J(T)^d>2L^d$, as required.
\end{proof}

\begin{lemma}\label{lem:angles}
Let $\beta=\pi-\gamma$. Then $m_T$ from~\eqref{eq:criterion} satisfies
\begin{equation}\label{eq:angles}
 m_T\le\frac{\eps}{2}\bigl(1-\cos(\beta/2)\bigr)^2,\qquad
 m_T\le\frac{\eps a}{8c}\le\frac{\eps}{8}.
\end{equation}
If $0<\alpha<\pi/3$, put $t=\alpha/2$ and $h=\tan t$. Then
\begin{equation}\label{eq:thin-target}
 J(D_\alpha)\ge 2\cos t+h\sin t
\end{equation}
implies~\eqref{eq:criterion}.
\end{lemma}

\begin{proof}
Orient the sides of lengths $a,b$ consecutively along the boundary of $T$.
Their vectors make an angle $\beta$, and their sum has length $c$.
The projection of the sum onto the angle bisector has length $(a+b)w$,
where $w=\cos(\beta/2)$. Hence $c\ge(a+b)w$. The law of cosines gives
\[
 a+b-c=\frac{4ab(1-w^2)}{a+b+c}
 \le\frac{4ab}{a+b}(1-w)\le2\sqrt{ab}(1-w).
\]
Substitution in~\eqref{eq:criterion} and $b\le c$ give the first bound
in~\eqref{eq:angles}. The second follows from \mbox{$a+b-c\le a$}.

If $\alpha<\pi/3$, then $\gamma\ge\pi/3$ implies $\alpha=\beta$, so
$w=\cos t$. Since $h=\tan t$,
\[
  2\cos t+h\sin t
  =\cos t+\frac{1}{\cos t}
  =2+\frac{(1-\cos t)^2}{\cos t}.
\]
Hence~\eqref{eq:thin-target} implies
\[
 b_p(\alpha)-1\ge\frac{(1-w)^2}{2w}
 >\frac{\eps}{2}(1-w)^2\ge m_T.\qedhere
\]
\end{proof}

\section{A lower bound from the longer diagonal}\label{sec:diagonal}

Let $t=\alpha/2$ and $h=\tan t$. The longer diagonal of $D_\alpha$ has
length $2\cos t$, so monotonicity gives $J(D_\alpha)\ge2\cos t$.
To prove~\eqref{eq:thin-target}, we need $J(D_\alpha)-2\cos t\ge h\sin t$.
We estimate this difference using the energy of the capacitary potential
of the diagonal inside $D_\alpha$.

\begin{lemma}\label{lem:energy}
Let $S\subset E$ be compact convex sets in the plane with
$\mathcal C=\capop(S)>0$. Put
\[
   \eta=\frac{1}{\mathcal C}\int_E|\nabla u_S|^p\,dx.
\]
Then $0\le\eta<1$ and $\capop(E)/\mathcal C\ge(1-\eta)^{-\eps}$.
\end{lemma}

\begin{proof}
For every $\tau\in\mathbb R$, $u_S+\tau(u_E-u_S)$ equals one on $S$
and is admissible by Section~\ref{subsec:potentials}. Its $p$-energy
is minimal at $\tau=0$, so the first variation gives
\[
 \int_{\mathbb R^2}|\nabla u_S|^{p-2}\nabla u_S\cdot\nabla u_E\,dx
 =\mathcal C.
\]
Since $\nabla u_E=0$ almost everywhere on $E$, H\"older's inequality gives
\[
 \mathcal C
 =\int_{E^c}|\nabla u_S|^{p-2}\nabla u_S\cdot\nabla u_E\,dx
 \le [(1-\eta)\mathcal C]^{(p-1)/p}\capop(E)^{1/p}.
\]
Since $\mathcal C>0$, we have $\eta<1$. Raising the inequality to the
power $p$ gives the stated bound for $\capop(E)$.
\end{proof}

\begin{proposition}\label{prop:diagonal}
Let $t=\alpha/2$, $h=\tan t$ and $h_*=3/(4\sqrt{q+2})$.
For $0<\alpha\le\pi/2$ with $h\le h_*$,
\begin{equation}\label{eq:diagonal}
 J(D_\alpha)\ge 2\cos t+h_*\sin t.
\end{equation}
\end{proposition}

\begin{proof}
Center $D_\alpha$ at the origin with its longer diagonal on the real axis.
Dilation by $1/\cos t$ gives the rhombus $E=\{(x,y):|x|+|y|/h\le1\}$
with diagonal $S=I_2$. Thus $\capop(S)=2^d C_S$ and $J(S)=2$.
With $\eta$ as in Lemma~\ref{lem:energy}, we have
\[
 J(D_\alpha)=\cos t\,J(E)\ge 2\cos t\,(1-\eta)^{-1/q}.
\]
Put $\lambda=hh_*/2$. Since $2\lambda\cos t=h_*\sin t$, it suffices to
show that $\eta\ge 1-(1+\lambda)^{-q}$.

On $\mathbb C\setminus S$ we use elliptic coordinates
$z=\cosh(g+i\theta)$, where $g>0$ and $\theta\in\mathbb R/(2\pi\mathbb Z)$.
The foci are the endpoints of $S$. Bonnaf\'e used ellipses to study the
capacity of segments in bounded domains~\cite{bonnafe}.
For $V(g,\theta)=v(\cosh(g+i\theta))$, the change of variables gives
\[
 \int_{\mathbb C\setminus S}|\nabla v|^p\,dx
 =\int_0^\infty\!\int_0^{2\pi}
 |\sinh(g+i\theta)|^d\bigl(V_g^2+V_\theta^2\bigr)^{p/2}\,d\theta\,dg.
\]
Write $U(g,\theta)=u_S(\cosh(g+i\theta))$. Along each curve of fixed
$\theta$, we have $|\sinh(g+i\theta)|\ge|\sin\theta|\cosh g$.
The weight $(\cosh g)^d$ in H\"older's inequality leads us to set
\[
 F_q(g)=\int_0^g(\cosh s)^{-q}\,ds,\qquad
 \mathcal I_q=F_q(\infty),\qquad f(g)=F_q(g)/\mathcal I_q.
\]
Since $q(p-1)=d$, we have $(\cosh g)^d F_q'(g)^{p-1}=1$.
To compare $f$ with $1-U$, observe that
\[
 \partial_g\log\!\left(|\sinh(g+i\theta)|^d f'(g)^{p-1}\right)
 =d\left(\frac{\sinh g\cosh g}{\sinh^2 g+\sin^2\theta}
                     -\tanh g\right)\ge0.
\]
The $p$-Laplacian of $f\circ g$ is
$|\sinh(g+i\theta)|^{-2}\partial_g(|\sinh(g+i\theta)|^d f'(g)^{p-1})$.
Thus $f\circ g$ is $p$-subharmonic in $\mathbb C\setminus S$.
Both $f(g(z))$ and $1-u_S(z)$ vanish on $S$ and tend to one at infinity.
For any $\delta>0$, the comparison principle on $g_0<g<g_1$ gives
$f-\delta\le1-U$ whenever $g_0$ is sufficiently small and $g_1$
sufficiently large. Letting $\delta\downarrow0$ gives $1-U\ge f$.

For $0<\theta<\pi/2$, the curve $g\mapsto\cosh(g+i\theta)$ lies in $E$
precisely for $0\le g\le G(\theta)$, where $G=G(\theta)$ satisfies
\[
 \cosh G\cos\theta+h^{-1}\sinh G\sin\theta=1.
\]
Put $r=\tan(\theta/2)$ and $s_h=h/\sqrt{1+h^2/2}$. Solving for
$\tanh(G/2)$ and using $1+\sqrt{1+h^2}\le 2\sqrt{1+h^2/2}$, we obtain
\[
 G\ge 2\tanh(G/2)=\frac{2hr}{1+\sqrt{1+h^2}}\ge r s_h.
\]
Applying H\"older's inequality with weight $(\cosh g)^d$ and then using
$1-U(G,\theta)\ge f(G)$, we obtain for almost every $\theta$
\[
\begin{aligned}
 \int_0^G|\sinh(g+i\theta)|^d|U_g|^p\,dg
 &\ge\sin^d\theta\int_0^G(\cosh g)^d|U_g|^p\,dg\\
 &\ge\sin^d\theta\,\frac{|1-U(G,\theta)|^p}{F_q(G)^{p-1}}
 \ge\mathcal I_q^{-p}\sin^d\theta\,F_q(G).
\end{aligned}
\]
Here $U(\cdot,\theta)$ is locally absolutely continuous on $(0,\infty)$
for almost every $\theta$. We first integrate over $[\delta,G]$ and then
let $\delta\downarrow0$, using continuity at $S$.

Since $F_q$ is increasing and concave with $F_q(0)=0$, we have
$F_q(G)\ge F_q(r s_h)\ge r F_q(s_h)$. Using
$r\sin^d\theta\ge r\sin\theta=1-\cos\theta$ and symmetry about both axes,
we obtain
\begin{equation}\label{eq:rhombus-energy}
 \int_E|\nabla u_S|^p\,dx
 \ge 4\mathcal I_q^{-p} F_q(s_h)\int_0^{\pi/2}(1-\cos\theta)\,d\theta
 = 2(\pi-2)\mathcal I_q^{-p} F_q(s_h).
\end{equation}

Substituting $\tanh s=\sin\theta$ in $\mathcal I_q$, integrating by parts
and using $\cos\theta\le e^{-\theta^2/2}$, we obtain
\[
 q\mathcal I_q=(q+1)\mathcal I_{q+2}
 =(q+1)\int_0^{\pi/2}\cos^{q+1}\theta\,d\theta
 \le\sqrt{\frac{\pi(q+1)}{2}}.
\]
By Section~\ref{subsec:potentials}, the function $1-f(g)$, extended
by one on $S$, is an admissible test function for $\capop(S)$. Since
$|\sinh(g+i\theta)|^2=\cosh^2 g-\cos^2\theta$ and $d-pq=-q$, we have
\[
\begin{aligned}
 \capop(S)&\le \mathcal I_q^{-p}\int_0^\infty \cosh^{-q}g
  \int_0^{2\pi}(1-\operatorname{sech}^2g\cos^2\theta)^{d/2}\,d\theta\,dg\\
 &\le 2\pi \mathcal I_q^{-\eps}(1-d^2/4).
\end{aligned}
\]
For the last inequality we used $(1-z)^{d/2}\le1-dz/2$ for $0\le z\le1$,
$\int_0^{2\pi}\cos^2\theta\,d\theta=\pi$ and
$\mathcal I_{q+2}/\mathcal I_q=q/(q+1)=d$.

Combining~\eqref{eq:rhombus-energy} with these upper bounds and using
$(q+2)/(q+1)=2-d$, we obtain
\[
 \frac{2\eta\sqrt{q+2}}{qF_q(s_h)}
 \ge\frac{8\sqrt2(\pi-2)}{\pi^{3/2}(2+d)\sqrt{2-d}}
 \ge\frac{3\sqrt6(\pi-2)}{2\pi^{3/2}}>\frac34.
\]
Here we applied the arithmetic--geometric mean inequality to
$2+d,2+d,2(2-d)$ and used $157/50<\pi<22/7$.
Thus $2\eta\ge qh_*F_q(s_h)$.

We now show that $\eta\ge1-(1+\lambda)^{-q}$.
Since $h\le h_*$, we have $qs_h^2\le qh_*^2<1$. By convexity,
$(1+v/2)^{-1/2}\le1-v/6$ on $[0,1]$, as one checks at the endpoints.
Integrating $(\cosh s)^{-q}\ge e^{-qs^2/2}\ge 1-qs^2/2$ gives
\[
 F_q(s_h)\ge s_h(1-qs_h^2/6)\ge\frac{s_h}{\sqrt{1+qs_h^2/2}}
 =\frac{h}{\sqrt{1+(q+1)h^2/2}}.
\]
By Bernoulli's inequality and the Cauchy--Schwarz inequality,
\[
 \frac{1-(1+\lambda)^{-q}}{q\lambda}
 =\int_0^1(1+\lambda s)^{-q-1}\,ds
 \le\left(\int_0^1\frac{ds}{(1+(q+1)\lambda s)^2}\right)^{1/2}
 =\frac1{\sqrt{1+(q+1)\lambda}}.
\]
Since $\lambda=hh_*/2\ge h^2/2$, it follows that
\[
 1-(1+\lambda)^{-q}\le\frac{q\lambda}{\sqrt{1+(q+1)h^2/2}}
 \le\frac{qh_*}{2}F_q(s_h)\le\eta.\qedhere
\]
\end{proof}

Small normalized area $|T|/c^2$ need not imply a small angle $\alpha$.
For example, the triangle with vertices $(0,0),(1,0),(0,\delta)$ has
$\alpha=\pi/2$ and $|T|/c^2=\delta/[2(1+\delta^2)]\to0$ as $\delta\downarrow0$.
When $\alpha$ stays away from zero, however, $|T|/c^2\to0$ forces $a/c\to0$.
For fixed $p$, compactness and~\eqref{eq:bm} then bound $b_p(\alpha)-1$
away from zero.

\begin{corollary}\label{cor:small-area}
For each $1<p<2$ there is a $\delta_p>0$ such that every triangle $T$
of longest side $c$ and area $0<|T|<\delta_p c^2$ satisfies
$J(T)>P(T)/2$.
\end{corollary}

\begin{proof}
Fix $p$ and set $\alpha_1=2\arctan h_*$, with $h_*$ as in
Proposition~\ref{prop:diagonal}. Since $h_*^2<9/32<1/3$, we have
$\alpha_1<\pi/3$. For $0<\alpha\le\alpha_1$, we have $h\le h_*$, so
\eqref{eq:diagonal} implies~\eqref{eq:thin-target}.
Lemmas~\ref{lem:angles} and~\ref{lem:triangle} then give $J(T)>P(T)/2$.

For $\alpha\in[\alpha_1,\pi/2]$, take the vertices of $D_\alpha$ to be
$(\pm\cos t,0)$ and $(0,\pm\sin t)$. Lemma~\ref{lem:capacity-continuity}
gives continuity of $b_p$ on this interval. Since $b_p(\alpha)>1$ by
the strict inequality in~\eqref{eq:bm}, we have
$m_0=\min_{\alpha_1\le\alpha\le\pi/2}(b_p(\alpha)-1)>0$.
If the side lengths are $a\le b\le c$, then $2|T|=ab\sin\alpha$
and $b\ge c/2$. Lemma~\ref{lem:angles} consequently gives
\[
 m_T\le\frac{\eps a}{8c}
         \le\frac{\eps}{2\sin\alpha_1}\frac{|T|}{c^2}.
\]
Taking $\delta_p=2m_0\sin\alpha_1/\eps$ gives $m_T<m_0$, so
Lemma~\ref{lem:triangle} applies.
\end{proof}

\section{Capacity estimates by conformal mapping}
\label{sec:conformal}

Since $b_p(\alpha)^d=\capop(D_\alpha)/(2^d C_S)$, we need a lower bound
for $\capop(D_\alpha)$ and an upper bound for $C_S$.
We obtain the first from logarithmic capacity and the second from an explicit
test function for the unit segment.

\begin{lemma}\label{lem:log}
Let $K$ be a segment of positive length or a rhombus, and denote its
logarithmic capacity by $\caplog(K)$. For $1<p<2$,
\begin{equation}\label{eq:log-lower}
  \capop(K) \ge 2\pi q^{\eps}\caplog(K)^d .
\end{equation}
\end{lemma}

\begin{proof}
By Section~\ref{subsec:potentials}, it suffices to consider
$u\in C_c^\infty(\mathbb R^2)$ with $0\le u\le1$ and $u=1$ near $K$.
Let $F:\{|w|>1\}\to\mathbb C\setminus K$ be the normalized conformal
map with $F(w)=cw+O(1)$ at infinity and $c=\caplog(K)>0$.
In the coordinates $w=e^{s+i\phi}$, put
$\ell=\log(\lvert F'(w)\rvert/c)$ and
$\mathcal Z=(0,\infty)\times(\mathbb R/2\pi\mathbb Z)$.
With $V(s,\phi)=u(F(w))$, we have
\[
  \int_{\mathbb R^2\setminus K}\lvert\nabla u\rvert^p\,dx
  = c^d\int_{\mathcal Z} e^{d(s+\ell)}
         \lvert\nabla V\rvert^p\,ds\,d\phi .
\]
The map $F$ extends continuously to the unit circle and maps it onto
$\partial K$. For a rhombus this follows from Carath\'eodory's theorem,
and for a segment from the explicit map in the proof of
Proposition~\ref{prop:conformal}, up to a similarity.
Thus $V(s,\phi)=1$ for all sufficiently small $s>0$ and
$V(s,\phi)=0$ for all sufficiently large $s$, uniformly in $\phi$.

Let $p'=p/\eps$. In H\"older's inequality the dual weight is
$e^{-q(s+\ell)}$. To cancel the factor $e^{-q\ell}$, we seek a
divergence-free field $X$ on $\mathcal Z$ with $\lvert X\rvert^{p'}=e^{q\ell}$
and flux $2\pi$ across each circle $s=\mathrm{const}$.

The function $F'(1/z)/c$ extends to a nonvanishing holomorphic function
on $\lvert z\rvert<1$ with value one at $z=0$.
Choose the branch $g=(F'/c)^{d/p}$ with $g(\infty)=1$. The
Cauchy--Riemann equations for $g(e^{s+i\phi})$ give
$\operatorname{div}X=0$ for $X=(\operatorname{Re}g,-\operatorname{Im}g)$.
By the mean-value property, the flux of $X$ across each circle
$s=\mathrm{const}$ in the direction of increasing $s$ is
$\int_0^{2\pi}\operatorname{Re}g\,d\phi=2\pi$. Integrating by parts
between two circles on which $V=1$ and $V=0$, respectively, gives $-\int_{\mathcal Z}X\cdot\nabla V\,ds\,d\phi=2\pi$.
Since $(d/p)p'=q$, we obtain
\[
  \int_{\mathcal Z}e^{-q(s+\ell)}\lvert X\rvert^{p'}\,ds\,d\phi
  = 2\pi\int_0^\infty e^{-qs}\,ds = \frac{2\pi}{q}.
\]
H\"older's inequality therefore gives
\[
  2\pi \le
   \left(\int_{\mathcal Z}e^{d(s+\ell)}\lvert\nabla V\rvert^p
                    \,ds\,d\phi\right)^{1/p}
   (2\pi/q)^{1/p'} .
\]
Taking the infimum gives \eqref{eq:log-lower}.
\end{proof}

\begin{proposition}\label{prop:conformal}
Let $0<q\le13/4$, $0\le\alpha\le\pi/2$, $x=\alpha/\pi$ and $D_0=I_2$. Then
\begin{equation}\label{eq:conformal}
  C_S \le U_C := 2\pi q^{\eps}4^{-d}(1+d^2/8),
  \qquad
  \log b_p(\alpha) \ge \frac{13}{20}x(1-x)-\frac d8 .
\end{equation}
The second inequality is strict when $\alpha>0$.
\end{proposition}

\begin{proof}
For $I_1$ the exterior conformal map is $F(w)=(w+w^{-1})/4$,
so $\caplog(I_1)=1/4$. Define $u(F(e^{s+i\phi}))=e^{-qs}$ for $s>0$ and
extend $u$ by one on $I_1$. By Section~\ref{subsec:potentials}, $u$ is an admissible
test function for $C_S$. Applying Parseval's identity to
$(1-e^{-2s-2i\phi})^{d/2}$, integrating the nonnegative terms in $s$
and using $d-pq=-q$, we obtain
\[
  C_S\le 2\pi q^{\eps}4^{-d}\sum_{n=0}^{\infty}
      a_n^2\frac{q}{q+4n},\qquad a_n=\frac{\lvert(-d/2)_n\rvert}{n!},
\]
where $(a)_n=a(a+1)\cdots(a+n-1)$ is the rising factorial, with $(a)_0=1$.
For $n\ge1$, the recurrence \mbox{$a_{n+1}/a_n=(n-d/2)/(n+1)$} gives
\[
 \frac{(q+4n)(a_n^2-a_{n+1}^2)}{q a_n^2}
 =\left(\frac1d+\frac12\right)
  \left(2-\frac{1+d/2}{n+1}\right)
  \frac{4n(1-d)+d}{n+1}.
\]
Since $d\le13/17<4/5$, each factor on the right is nondecreasing in
$n$ and decreasing in $d$. The minimum occurs at $n=1$, $d=13/17$ and equals
$\frac{29}{13}(1-(21/68)^2)>2$. Hence
\[
 \sum_{n\ge1}a_n^2\frac{q}{q+4n}
 \le\frac12\sum_{n\ge1}(a_n^2-a_{n+1}^2)
 \le\frac{a_1^2}{2}=\frac{d^2}{8},
\]
which proves the upper bound for $C_S$.

For $\alpha=0$, the second inequality follows from $b_p(0)=1$.
For $\alpha>0$, center $D_\alpha$ at the origin with vertices
$(\pm\cos(\alpha/2),0)$ and $(0,\pm\sin(\alpha/2))$.
Let $F$ now denote the normalized exterior map of $D_\alpha$ and set
$c=\caplog(D_\alpha)$. By uniqueness, $F$ commutes with reflection
in each coordinate axis. Its boundary extension is a homeomorphism, so
the points on the unit circle mapping to the vertices of the rhombus
are $1,i,-1,-i$. The exterior Schwarz--Christoffel formula
\cite[Eq.~(11)]{chuaqui} gives
\[
  F'(w)=c(1-w^{-2})^{1-x}(1+w^{-2})^x .
\]
Indeed, the exterior domain has angles $(2-x)\pi$ at the vertices on the real axis
and $(1+x)\pi$ at the other two vertices. The arc
$w=e^{iu}$, $0<u<\pi/2$, maps to a side of length one.
Integrating $\lvert F'(e^{iu})\rvert$ along this arc and evaluating the
resulting beta integral gives
\[
  1=2c\int_0^{\pi/2}(\sin u)^{1-x}(\cos u)^x\,du,
  \qquad
  c=\frac{\sqrt\pi}{2\Gamma(1-x/2)\Gamma((1+x)/2)} .
\]
Since $\caplog(I_2)=1/2$, set
$L(x)=\log(\caplog(D_\alpha)/\caplog(I_2))=\log(2c)$.
Euler's limit formula gives
\[
  e^{L(x)}=\frac{\Gamma(1)\Gamma(1/2)}
                  {\Gamma(1-x/2)\Gamma((1+x)/2)}
  =\prod_{n=0}^{\infty}
      \left(1+\frac{x(1-x)}{(2n+1)(2n+2)}\right).
\]
The powers of the truncation index cancel since
$1+1/2=(1-x/2)+(1+x)/2$. Each factor in the product is $1+z$ with
$0\le z\le1/8$. On this interval
$\log(1+z)\ge 2z/(2+z)\ge16z/17$. Thus
\[
 L(x)\ge\frac{16}{17}x(1-x)
 \sum_{n=0}^\infty\frac{1}{(2n+1)(2n+2)}
 =\frac{16\log 2}{17}x(1-x)>\frac{13}{20}x(1-x),
\]
where the last inequality follows from
$\log 2=2\operatorname{arctanh}(1/3)>2(1/3+1/81)=56/81$.
Finally, \eqref{eq:log-lower} and $C_S\le U_C$ give
\[
  \log b_p(\alpha)\ge L(x)-\frac{1}{d}\log(1+d^2/8)
                  \ge L(x)-\frac{d}{8}.\qedhere
\]
\end{proof}

\section{Capacity estimates from inverse curvature flow}\label{sec:flow}

Xiao~\cite[\S3]{xiao-area} used inverse mean curvature flow to obtain
upper bounds for variational $p$-capacity. In the plane, we use inverse
curvature flow to construct coordinates outside a convex polygon or segment.
A test function of the flow parameter gives an upper bound for $C_S$.
A divergence-free vector field gives a lower bound for the capacity of
the polygon or segment. We apply the latter bound to $D_\alpha$.

\begin{proposition}\label{prop:flow}
Let $1<p<2$ and $0<\alpha\leq\pi/2$. Set
\begin{equation}\label{eq:flow-kernel}
 A=\pi\sqrt{q/8},\qquad H=\alpha\sqrt{q/2},\qquad
 K(A,H)=\frac{\cosh A+\cosh(A-H)}{\sinh A} .
\end{equation}
Then
\begin{equation}\label{eq:flow-bounds}
 C_S\leq U_H:=2^{1+\eps}q^{\eps/2}d^{-1/2},
 \qquad
 b_p(\alpha)^q\geq\frac{\sqrt{8}\,d^{(q+1)/2}}{K(A,H)} .
\end{equation}
More generally, let $E$ be a convex polygon of perimeter $P>0$, with side
lengths $\ell_j$ and outward unit normals at angles $\phi_j$. Write
\[
 \mu=\frac{1}{P}\sum_j\ell_j\delta_{\phi_j},\qquad
 \widehat{\mu}(m)=\int_{0}^{2\pi}e^{-im\phi}\,d\mu(\phi),\qquad
 \mathcal E=\sum_{m\in\mathbb Z}\frac{|\widehat{\mu}(m)|^2}{q+2m^2},
\]
where the integral is over the circle. Then
\begin{equation}\label{eq:polygon}
 \capop(E)\geq P^d(2\pi/\mathcal E)^\eps .
\end{equation}
For a segment of length $\ell$, take $P=2\ell$ and let $\mu$ assign
mass $1/2$ to each of the two unit directions perpendicular to the
segment. Then \eqref{eq:polygon} holds.
\end{proposition}

\begin{proof}
Let $s_0(\phi)=\max_{x\in E}x\cdot(\cos\phi,\sin\phi)$ be the support
function of the polygon or segment $E$. In the sense of distributions on the circle, $s_0+s_0''=P\mu$, the
surface area measure of $E$. Indeed, between consecutive angles $\phi_j$ the support function is
the scalar product of a fixed vertex with $(\cos\phi,\sin\phi)$, so
$s_0''=-s_0$ there. At $\phi_j$ the derivative of $s_0$ has a jump of
size $\ell_j$. For a segment the two jumps are both equal to its length.

For $r>0$, let $k_r$ be the $2\pi$-periodization of
$(4\pi r)^{-1/2}\exp(-x^2/(4r))$. Thus $\int_0^{2\pi}k_r\,d\phi=1$.
We use convolution with respect to $d\phi$ for functions and $d\mu$ for
the measure $\mu$. Set
\[
 s(r,\phi)=e^r(k_r*s_0)(\phi),\qquad
 \sigma(r,\phi)=P(k_r*\mu)(\phi).
\]
The heat equation and the identity for $s_0+s_0''$ give
$\rho:=s+s_{\phi\phi}=s_r=e^r\sigma>0$. The convolution $k_r*s_0$
averages the support functions of rotations of $E$, so $s$ is itself a
support function. With $n=(\cos\phi,\sin\phi)$ and $\tau=n_\phi$, the
corresponding strictly convex curve has parametrization
\[
 X=sn+s_\phi\tau,\qquad X_\phi=\rho\tau,\qquad
 X_r=\rho n+\rho_\phi\tau .
\]
The radius of curvature is $\rho$, and the outward normal velocity
is $X_r\cdot n=\rho$. Thus the curves evolve by inverse curvature flow,
as in the planar case of~\cite[Example~1.3]{smoczyk}.
Let $E_r$ be the enclosed convex set. Since $s_r>0$, we have
$E_{r_1}\subset\operatorname{int} E_{r_2}$ for $0<r_1<r_2$.
As $r\downarrow0$, $s(r,\cdot)\to s_0$ uniformly, so $E_r\to E$
in Hausdorff distance~\cite[Theorem~3.2]{hug-weil}. As $r\to\infty$,
$e^{-r}s(r,\cdot)$ converges uniformly to
$(2\pi)^{-1}\int_0^{2\pi}s_0\,d\phi=P/(2\pi)>0$.
Thus for each $x\notin E$, the number $r(x)=\inf\{r>0:x\in E_r\}$
is positive and finite. By continuity and strict nesting,
$x\in\partial E_{r(x)}$ and $x$ lies on no other curve.
This also holds for a segment.
The Jacobian of the coordinate map and the gradient
of the flow parameter are given by
\[
 dx=\rho^2\,dr\,d\phi,\qquad \nabla r=n/\rho .
\]

To estimate $\capop(E)$ from above, set
$M(r)=\int_0^{2\pi}\rho(r,\phi)^d\,d\phi$.
Apply $(a+b)^d\le a^d+b^d$ first to the terms
$\ell_j k_r(\phi-\phi_j)$ of $\sigma$, then to the translated Gaussians
in $k_r$. Integrating these Gaussians gives
\[
 M(r)\le e^{dr}(4\pi r)^{\eps/2}d^{-1/2}\sum_j\ell_j^d .
\]

For a function of $r$ alone, the energy is $\int_0^\infty |v'|^p M\,dr$.
Replacing $M$ by its upper bound gives the weight $w(r)=e^{dr}r^{\eps/2}$
up to a constant. For $v(0)=1$ and $v(\infty)=0$, equality in H\"older's
inequality for $1=-\int_0^\infty v'\,dr$ holds when $-v'$ is proportional to
$w^{-1/(p-1)}=r^{-1/2}e^{-qr}$. We therefore take
\[
 v(r)=\sqrt{\frac q\pi}\int_r^\infty t^{-1/2}e^{-qt}\,dt
\]
and extend $v$ by one on $E$. By Section~\ref{subsec:potentials} and the identities
$pq-d=q$ and $p-\eps=1$, we obtain
\[
\begin{aligned}
 \capop(E)&\le\int_0^\infty |v'(r)|^p M(r)\,dr\\
 &\le \left(\frac q\pi\right)^{p/2}(4\pi)^{\eps/2}d^{-1/2}
 \sum_j\ell_j^d\int_0^\infty r^{-1/2}e^{-qr}\,dr
 =(2\sqrt q)^\eps d^{-1/2}\sum_j\ell_j^d .
\end{aligned}
\]
The surface area measure of the unit segment has two atoms of mass $1$.
This gives the first bound in \eqref{eq:flow-bounds}.

To prove~\eqref{eq:polygon}, define the vector field $Y=e^{-r}n$ on
$\mathbb R^2\setminus E$. Computing the divergence in the orthonormal
frame $(n,\tau)$ gives $\operatorname{div}n=1/\rho$, since $|n|=1$
and $\partial_\tau n=\tau/\rho$. As $n\cdot\nabla r=1/\rho$, we have
$\operatorname{div}Y=0$. Its outward flux across each curve is
$e^{-r}\int_0^{2\pi}\rho(r,\phi)\,d\phi=P$. Take a smooth compactly
supported test function $v$ equal to one on a neighborhood of $E$, as in
Section~\ref{subsec:potentials}. Since $E_\eta\to E$ in Hausdorff distance,
$v=1$ on $\partial E_\eta$ for small $\eta>0$. The outward unit normal to
$\{r>\eta\}$ there is $-n$, so integration by parts gives
\[
 -\int_{\{r>\eta\}}Y\cdot\nabla v\,dx
 =e^{-\eta}\int_0^{2\pi}v(X(\eta,\phi))\rho(\eta,\phi)\,d\phi
 = P .
\]
The $m$th Fourier coefficient of $\sigma(r,\cdot)$ is
$P e^{-m^2r}\widehat\mu(m)/(2\pi)$. Since $p'=p/(p-1)=q+2$,
Parseval's identity gives
\[
 \int_{\mathbb R^2\setminus E}|Y|^{p'}\,dx
 =\int_0^\infty e^{-qr}\int_0^{2\pi}\sigma^2\,d\phi\,dr
 =\frac{P^2}{2\pi}\sum_{m\in\mathbb Z}
        \frac{|\widehat{\mu}(m)|^2}{q+2m^2}
 =\frac{P^2}{2\pi}\mathcal E .
\]
Since $|\widehat{\mu}(m)|\leq1$, the series converges.
H\"older's inequality applied to the flux identity gives $P\leq\|Y\|_{L^{p'}(\mathbb R^2\setminus E)}\|\nabla v\|_{L^p}$.
Taking the infimum over admissible $v$ proves \eqref{eq:polygon}.

It remains to deduce the lower bound for $b_p(\alpha)$.
For $D_\alpha$, the normalized surface area measure has four atoms of
mass $1/4$. After a rotation their angles are $0,\alpha,\pi,\pi+\alpha$. The odd Fourier
coefficients vanish and $|\widehat{\mu}(2m)|^2=(1+\cos(2m\alpha))/2$.
Let $\lambda=\sqrt{q/8}$ and let $G$ be the $2\pi$-periodization of
$e^{-\lambda|x|}$. Its $m$th Fourier coefficient is
$\lambda/[\pi(\lambda^2+m^2)]$. For $0\le x\le2\pi$, summing the
geometric series gives $G(x)=\cosh(\lambda(\pi-x))/\sinh(\pi\lambda)$.
Since $A=\pi\lambda$ and $H=2\alpha\lambda$, we obtain
\[
 \mathcal E=\frac{\pi}{2\sqrt{8q}}\bigl(G(0)+G(2\alpha)\bigr)
           =\frac{\pi}{2\sqrt{8q}} K(A,H).
\]
Since $P(D_\alpha)=4$ and
$b_p(\alpha)^d=\capop(D_\alpha)/(2^d C_S)$, \eqref{eq:polygon} and
the bound $C_S\leq U_H$ yield
\[
 b_p(\alpha)^d\geq\left(\frac{\sqrt{8}}{K(A,H)}\right)^\eps
                      \sqrt{d}.
\]
Raising both sides to the power $1/\eps$ proves the second bound in
\eqref{eq:flow-bounds}.
\end{proof}

\section{Proof of Theorem~\ref*{thm:main}}\label{sec:assembly}

By Lemma~\ref{lem:triangle}, it suffices to show that $b_p(\alpha)-1>m_T$.
For $0<\alpha\le\pi/2$, let $t=\alpha/2$ and $h=\tan t$.
To combine~\eqref{eq:conformal} and~\eqref{eq:flow-bounds}, set
\begin{equation}\label{eq:threshold}
 x=\frac{\alpha}{\pi},\qquad Y=\max\{x,H/4\},
 \qquad H=2Ax,\quad A=\pi\sqrt{q/8}.
\end{equation}
For $Y\le1/5$ we use the diagonal estimate. For $Y\ge1/5$ we pass
from~\eqref{eq:conformal} to~\eqref{eq:flow-bounds} at $A=2$, where
$x=H/4$ and $3<q=32/\pi^2<13/4$.

\begin{lemma}\label{lem:thin}
If $Y\le1/5$, then $J(D_\alpha)\ge 2\cos t+h\sin t$.
\end{lemma}

\begin{proof}
We have $t\le\pi/10$ and $H\le4/5$. Since $\tan t/t$ is increasing
and $qt^2=H^2/2$,
\[
 (q+2)h^2\le\frac{100}{\pi^2}\tan^2(\pi/10)
 \left(\frac{H^2}{2}+2t^2\right)
 \le\frac{2+32/\pi^2}{5+2\sqrt5}<\frac9{16}.
\]
Here we used $\tan^2(\pi/10)=1/(5+2\sqrt5)$, $32/\pi^2<13/4$ and
$\sqrt5>13/6$. Thus $h\le h_*$, and the result follows
from Proposition~\ref{prop:diagonal}.
\end{proof}

\begin{lemma}\label{lem:endpoints}
Suppose $Y\ge1/5$. Set $X=\min\{Y,1/3\}$ and $\delta=(2-4X)^2-4/9$.
Then
\[
 \log b_p(\alpha)>\eps\left(\frac18-\frac{\delta}{10}\right).
\]
In particular, $\log b_p(\alpha)>\eps/40$ for all such $Y$, and
$\log b_p(\alpha)>\eps/8$ if $\alpha\ge\pi/3$.
\end{lemma}

\begin{proof}
When $\alpha\ge\pi/3$ we have $Y\ge x\ge1/3$, so $X=1/3$ and $\delta=0$.
The resulting lower bound for $\log b_p(\alpha)$ matches the upper bound
$\eps/8$ for $m_T$ in~\eqref{eq:angles}. In general, $1/5\le X\le1/3$ gives
$0\le\delta\le(6/5)^2-4/9<1$. We use $\delta$ in both estimates since
\[
 X(1-X)=\frac29-\frac{\delta}{16},\qquad
 (2-4X)^2=\frac49+\delta.
\]

Suppose first that $A\le2$. Then $X\le Y=x\le1/2$ and
$q\le32/\pi^2<13/4$. Proposition~\ref{prop:conformal} gives
\[
 \log b_p(\alpha)\ge\frac{13}{20}X(1-X)-\frac d8
 =\frac{\eps}{8}+\frac7{360}-\frac{13}{320}\delta
 >\eps\left(\frac18-\frac{\delta}{10}\right).
\]
Indeed, $\eps=1/(q+1)>2/9$ and $0\le\delta<1$, so
\[
 \left(\frac{13}{320}-\frac{\eps}{10}\right)\delta
 \le\left(\frac1{24}-\frac1{45}\right)\delta<\frac7{360}.
\]

Now suppose that $A\ge2$. Then $H=4Y\ge4X$. For $0\le H\le A$,
\[
 \partial_A K=-\frac{1+\cosh H}{\sinh^2 A}<0,\qquad
 \partial_H K=-\frac{\sinh(A-H)}{\sinh A}\le0.
\]
Since $4X\le4/3<2$, we have $K(A,H)\le K(A,4X)\le K(2,4X)$.
For $z^2\le3/2$, comparison of the power series with a geometric series gives
\[
 \cosh z\le1+\frac{z^2/2}{1-z^2/12}\le1+\frac47 z^2.
\]
Also, $\sinh 2>2+2^3/6+2^5/120=18/5$, so
$\coth 2=\sqrt{1+1/\sinh^2 2}<26/25$. Taking $z=2-4X$, we have
$z^2=4/9+\delta<3/2$ and hence
\[
 K(2,4X)<\frac{26}{25}+\frac5{18}\left(1+\frac47
 \left(\frac49+\delta\right)\right)
 <\frac{100}{63}\left(\frac78+\frac{\delta}{10}\right).
\]
The last inequality follows by comparing constant terms, since the
coefficients of $\delta$ agree.
Set $N(q)=\sqrt8\,d^{(q+1)/2}$. Since
$2(\log N)'=1/q-\log(1+1/q)>0$ and $q\ge32/\pi^2>3$,
we have $N(q)>N(3)=9\sqrt2/8>100/63$. By~\eqref{eq:flow-bounds},
\[
 q\log b_p(\alpha)\ge\log\frac{N(q)}{K(A,H)}
 \ge1-\frac{K(A,H)}{N(q)}>\frac18-\frac{\delta}{10}.
\]
The result follows since $1/q>\eps$ and $0\le\delta<1$.
\end{proof}

\begin{proof}[Proof of Theorem~\ref{thm:main}]
Let $\gamma$ be the largest angle of a nondegenerate triangle $T$.
Set $\beta=\pi-\gamma$, $\alpha=\min\{\gamma,\beta\}$ and
define $Y$ by~\eqref{eq:threshold}.
If $Y\le1/5$, then
$\alpha\le\pi/5<\pi/3$, so Lemmas~\ref{lem:thin} and~\ref{lem:angles}
give $b_p(\alpha)-1>m_T$.

Suppose $Y>1/5$. If $\alpha<\pi/3$, then $\beta=\alpha$ and
\eqref{eq:angles} gives
\[
 m_T\le\frac{\eps}{2}(1-\sqrt3/2)^2<\frac{\eps}{40}.
\]
If $\alpha\ge\pi/3$, then $m_T\le\eps/8$ by~\eqref{eq:angles}.
In both cases Lemma~\ref{lem:endpoints} gives
$b_p(\alpha)-1\ge\log b_p(\alpha)>m_T$.

Lemma~\ref{lem:triangle} now gives $J(T)>P(T)/2$ for every nondegenerate
triangle. By the reduction in Section~\ref{sec:triangles}, every minimizer
of $J/P$ is a segment or a triangle. Since $J(I_s)=s=P(I_s)/2$, the minimum is $1/2$,
attained at perimeter $P$ precisely by segments of length $P/2$.
\end{proof}

\begin{corollary}\label{cor:compactness}
Fix $1<p<2$ and $P>0$. If $P(K_j)=P$ and
$\capop(K_j)\to\capop(I_{P/2})$ for compact convex sets $K_j$, then
there are rigid motions $g_j$ for which $g_jK_j\to I_{P/2}$ in Hausdorff
distance.
\end{corollary}

\begin{proof}
Suppose that, for some $\eta>0$, there is a subsequence such that each
of its sets has Hausdorff distance at least $\eta$ from every segment
of length $P/2$. Translate each set in the subsequence so that it
contains the origin. The diameter bound $\operatorname{diam} K_j\le P/2$
and the Blaschke selection theorem give a further subsequence converging
to a compact convex set $K$.
Continuity of perimeter gives $P(K)=P$, and Lemma~\ref{lem:capacity-continuity}
gives $\capop(K)=\capop(I_{P/2})$.
The equality case of Theorem~\ref{thm:main} implies that $K$ is a segment
of length $P/2$, contradicting the assumed lower bound on the Hausdorff
distance from every such segment. We can therefore choose segments $S_j$ of length $P/2$
such that the Hausdorff distance from $K_j$ to $S_j$ tends to zero.
A rigid motion taking $S_j$ to $I_{P/2}$ gives the conclusion.
\end{proof}

\section*{Acknowledgments}
The author used GPT-6.2 Astra (OpenAI) to find a proof of
Theorem~\ref{thm:main} and then helped the model in simplifying the proof and rewriting the manuscript. The author takes full responsibility for the content of this article.

\end{document}